\documentclass[11pt]{amsart}
\usepackage[T1]{fontenc}
\usepackage[utf8]{inputenc}
\usepackage{lmodern}
\usepackage[margin=1.15in]{geometry}
\usepackage{amsmath,amssymb,amsthm,mathtools}
\usepackage{enumitem}
\usepackage{microtype}
\usepackage{xcolor}
\usepackage{xurl}
\usepackage[colorlinks=true,linkcolor=blue!50!black,citecolor=green!40!black,urlcolor=blue!50!black]{hyperref}
\usepackage[capitalise,nameinlink]{cleveref}

\theoremstyle{plain}
\newtheorem{theorem}{Theorem}[section]
\newtheorem{proposition}[theorem]{Proposition}
\newtheorem{lemma}[theorem]{Lemma}
\newtheorem{corollary}[theorem]{Corollary}
\newtheorem{maintheorem}{Theorem}

\theoremstyle{definition}
\newtheorem{definition}[theorem]{Definition}
\theoremstyle{remark}

\crefname{maintheorem}{Theorem}{Theorems}

\DeclareMathOperator{\Aut}{Aut}
\DeclareMathOperator{\Inn}{Inn}
\DeclareMathOperator{\Out}{Out}
\DeclareMathOperator{\Hom}{Hom}
\DeclareMathOperator{\Map}{Map}
\DeclareMathOperator{\cost}{cost}
\DeclareMathOperator{\Fix}{Fix}
\DeclareMathOperator{\Cos}{Cos}
\newcommand{\F}{\mathbb{F}}
\newcommand{\Frat}{\Phi}
\newcommand{\nc}[1]{\overline{#1}}
\newcommand{\Hh}{\widehat{H}}
\newcommand{\cM}{\mathcal{M}}
\newcommand{\nsub}{\trianglelefteq}
\newcommand{\doi}[1]{\href{https://doi.org/#1}{\nolinkurl{doi:#1}}}
\newcommand{\arxiv}[1]{\href{https://arxiv.org/abs/#1}{\nolinkurl{arXiv:#1}}}

\allowdisplaybreaks
\newcommand{\Z}{\mathbb{Z}}
\begin{document}

\title{Finite groups have no nontrivial periodic\\ automorphism towers}
\author{Hazel Mak}
\date{24 December 2026}

\begin{abstract}
We show that, up to isomorphism, the automorphism tower $\Aut^n(G)$ of a finite group $G$
cannot be periodic unless it is constant. This answers a question of Simon Thomas in the negative. In other
words, if the $n$-fold iterated automorphism group $\Aut^n(G)$ is isomorphic to $G$ for some $n\ge1$, then already
$\Aut(G)\cong G$. The core of the proof is a pair
of inequalities for finite $p$-groups that may be of separate interest. First, the elementary abelian rank never
drops: $a(P)\le a(\Aut P)$ for every finite nonabelian $p$-group $P$. Second, when $\Aut P$ is a $p$-group and the
rank does not grow, a natural measure of how far $P$ is from having a \emph{normal} elementary abelian subgroup of
largest order strictly decreases, unless it is already zero. In a periodic tower both quantities are constant, and
what remains is a short analysis of $p$-groups with a normal elementary abelian subgroup of largest order. The
argument was found by a system of AI agents, which also produced a complete formal proof of the theorem in
Lean; an appendix describes how.
\end{abstract}

\maketitle

\section{Introduction}\label{sec:intro}

\subsection{The question}
For a group $G$ put $\Aut^0(G)=G$ and $\Aut^{i+1}(G)=\Aut(\Aut^i(G))$. If $G$ is finite with trivial centre, each
group in this sequence embeds in the next as the subgroup of inner automorphisms, and Wielandt \cite{Wielandt} proved
in 1939 that the sequence becomes constant. If $G$ has a nontrivial centre, the map $G\to\Aut(G)$ given by conjugation is no
longer injective, orders can go down as well as up, and much less is known. Thomas asked whether the sequence can be
eventually periodic without being eventually constant, up to isomorphism \cite[Question~5.2.5]{ThomasBook}. Starting at
the first periodic term, one can put the question as follows \cite{ThomasMO}: is there a finite group $G$ with
$\Aut^n(G)\cong G$ for some $n\ge2$ but $\Aut(G)\not\cong G$? The answer is no.

\begin{maintheorem}\label{thm:main}
Let $G$ be a finite group with $\Aut^n(G)\cong G$ for some $n\ge1$. Then $\Aut(G)\cong G$.
\end{maintheorem}

Finiteness matters here: Bettelini \cite{Bettelini} constructs infinite groups of every finite period.

\subsection{The idea}
Suppose that $G_0,G_1,\dots,G_n\cong G_0$ is a periodic tower, with $G_{i+1}=\Aut(G_i)$. A numerical invariant that
can only move in one direction along $G\mapsto\Aut(G)$ must be constant on it. So one looks for a monotone invariant,
and then studies the groups for which it stands still.

The obvious candidate is the order, and it fails badly. A reduction described in \cref{sec:background} lets us assume
that all $G_i$ are $p$-groups. For $p$-groups it was long hoped that $|P|$ divides $|\Aut P|$, apart from obvious
exceptions, but Gonz\'alez-S\'anchez and Jaikin-Zapirain \cite{GSJZ} showed that for every prime $p$ there are
$p$-groups for which $|\Aut P|/|P|$ is arbitrarily small.

What does not fail is the rank. Let $a(P)$ be the largest $k$ for which $P$ contains an elementary abelian subgroup of
order $p^k$. We call a subgroup reaching this bound a \emph{maximum} of $P$.

\begin{maintheorem}\label{thm:rank}
If $P$ is a finite nonabelian $p$-group, then $a(P)\le a(\Aut P)$. The inequality is strict if $P$ has a nontrivial
abelian direct factor.
\end{maintheorem}

The mechanism is easy to describe. Let $M$ be a maximum of $P$. Conjugation sends $M$ to an elementary abelian
subgroup of $\Aut P$, but the central part $M\cap Z(P)$ is lost on the way. To pay for the loss we use automorphisms
of the form $g\mapsto d(g)g$, where $d$ takes values in a suitable elementary abelian normal subgroup. Such maps have
been used since Gasch\"utz \cite{Gaschutz} to produce outer automorphisms. Here we need many of them, commuting with
each other and with the image of $M$. Counting them is a question about cocycles, and there are always just enough.

``Just enough'' is the point. In a periodic tower there is equality at every step, and equality in a counting argument
carries information. Here it says that a certain module is free, and hence that multiplication by a certain
two-dimensional cohomology class is an isomorphism. From this rigidity we can squeeze out a second monotone quantity.
For a maximum $M$ with normal closure $\nc M$, let its \emph{cost} be $\log_p|[\nc M,\nc M]|$, and let $q(P)$ be the
least cost of a maximum of $P$. An abelian group generated by elements of order $p$ is elementary abelian, so
$q(P)=0$ exactly when $P$ has a normal maximum.

\begin{maintheorem}\label{thm:cost}
Let $P$ be a finite nonabelian $p$-group such that $\Aut P$ is a $p$-group and $a(\Aut P)=a(P)$. Then
$q(\Aut P)\le\max(q(P)-1,\,0)$.
\end{maintheorem}

In a periodic tower of $p$-groups the rank is constant by \cref{thm:rank}, so \cref{thm:cost} applies at each step.
Since $q$ is periodic as well, $q=0$ throughout: every group in the tower has a \emph{normal} maximum. This is where
the problem opens up. With a normal maximum in hand the order, useless at the start, becomes monotone and therefore
constant, and the few cases that remain can be excluded by hand (\cref{sec:end,sec:proof}).

\subsection{What is known and what we add}\label{ssec:new}
Much of what we use is standard or was already in the literature, and for this we only give references.

\emph{Known.} The existence of outer automorphisms of $p$-power order
\cite{Gaschutz}, even ones acting trivially on $P/\Frat(P)$ \cite{Muller}; the description of the maps
$g\mapsto d(g)g$ by cocycles \cite{Schmid}; the basic lower bound for the number of cocycles, which is a special case of
a lemma of K{\i}zmaz \cite[Lemma~2.1]{Kizmaz} and is also contained in work of Gong, Chen, Wu and Cosme-Ll\'opez
\cite[Lemma~2.1]{Gong}; and freeness when equality holds \cite[Lemma~2.3]{Gong}, see also
\cite[Proposition~3.4]{Kizmaz} for a special case.

\emph{What we add.} First, \cref{thm:rank} in this generality, for all nonabelian $p$-groups. The one case that
needs a further idea is that of a normal maximum, which is settled by \cref{lem:strict}. Second, the invariant $q$ and
\cref{thm:cost}, the propagation of equality in \cref{lem:prop}, and the lemmas of \cref{sec:end} on $p$-groups with a
normal maximum; we have not found these in the literature.

The reduction to $p$-groups in \cref{sec:background} is not a main point of this paper, and we only sketch it.

\subsection*{Notation}
All groups are finite except where we say otherwise, and $p$ is a prime. We write ${}^gx=gxg^{-1}$, $[g,x]=gxg^{-1}x^{-1}$, and $c_g\in\Aut P$ for the
map $x\mapsto{}^gx$. For $H\le P$ we write $c(H)$ for the image of $H$ in $\Inn P$. We put $S(P)=\Omega_1(Z(P))$, the
subgroup of central elements of order dividing $p$. We use constantly that \emph{an element of order $p$ centralising
a maximum $M$ lies in $M$}; in particular $M\cap Z(P)=S(P)$ for every maximum $M$.

\section{Background}\label{sec:background}

\subsection{Reduction to \texorpdfstring{$p$}{p}-groups}
The theorem on $p$-groups that we shall prove is the following.

\begin{theorem}\label{thm:pgroups}
Let $n\ge1$ and let $P_0,P_1,\dots$ be finite $p$-groups with $P_{i+1}\cong\Aut(P_i)$ and $P_{i+n}\cong P_i$ for all
$i$. Then $P_1\cong P_0$.
\end{theorem}

\begin{proposition}\label{prop:reduction}
If \cref{thm:pgroups} holds for every prime $p$, then \cref{thm:main} holds.
\end{proposition}

A complete proof is part of the formal proof described in \cref{sec:method}. We sketch the argument. Let $G$ be a
counterexample to \cref{thm:main}, put $G_i=\Aut^i(G)$, and let $Z_\infty(X)$ denote the hypercentre of $X$.

\emph{Splitting off a complete group.} The kernel of the natural map $G_i\to G_{i+1}/Z_\infty(G_{i+1})$ given by
conjugation is contained in $Z_\infty(G_i)$. So the order of $G_i/Z_\infty(G_i)$ does not go down; hence it is constant,
and these quotients are all isomorphic, to $K$ say. Conjugation also maps the last term of the lower central series of $G_i$ onto that of
$G_{i+1}$. The orders of these terms do not go up, so they are constant too, and it follows that the last term meets
$Z_\infty(G_i)$ trivially. Finally, if $p$ divides $|Z_\infty(G_i)|$, then $K$ has no quotient $C_p\times C_p$. Otherwise there would
be so many automorphisms $g\mapsto g\,u(g)$ with $u\in\Hom(K,\Omega_1(Z_p))$, where $Z_p$ is the Sylow $p$-subgroup of
$Z(G_i)$, that certain $p$-subgroups would keep growing along the tower. From these three facts one obtains that
$K$ is complete and that $G_{i+1}\cong K\times Z_\infty(G_{i+1})$ for all $i$. By periodicity, $G\cong K\times N$ with
$N$ nilpotent. For $n=1$, and if $G$ acts on $Z_\infty(G)$ by inner automorphisms of $Z_\infty(G)$, this is due to Ochoa
\cite[Lemma~3.2]{OchoaStable}.

\emph{Removing it.} For such a product we have \cite[Lemma~3.3]{OchoaStable}, see also \cite{BCM},
\[
\Aut(K\times N)\cong K\times\bigl(\Hom(K,Z(N))\rtimes\Aut N\bigr).
\]
Suppose first that $|K/K'|$ is odd. Inversion on $\Hom(K,Z(N))$ extends to an automorphism of the semidirect product. All
the second factors in the tower are nilpotent, and in a nilpotent group an element of odd order that is inverted by some
element is trivial. Applied one step further up the tower, this forces $\Hom(K,Z(N))=1$. So
$\Aut^i(G)\cong K\times\Aut^i(N)$ for all $i$, and $N$ is a counterexample as well. If $|K/K'|$ is even, the same
reasoning applies to the part of $N$ of odd order, while a comparison of the ranks of elementary abelian $2$-subgroups shows that the
Sylow $2$-subgroup of the second factor is the same at every step, up to isomorphism. In this case the odd part of $N$ is a
counterexample.

\emph{Separating the primes.} So we may assume that $G$ is nilpotent. If $\Aut X$ is nilpotent then so is $X$, and
going round the tower we see that all $G_i$ are nilpotent. The automorphism group of $G_i$ is the direct product of
those of its Sylow subgroups. If $P$ is a noncyclic $p$-group and $\Aut P$ is nilpotent, then $\Aut P$ is a $p$-group.
The same is true if $P$ is a cyclic $2$-group.
Cyclic Sylow $p$-subgroups with $p$ odd do not occur: for the largest such $p$ the Sylow $p$-subgroup would keep shrinking.
Hence the Sylow $p$-subgroups of the $G_i$ form a tower as in \cref{thm:pgroups} for each $p$, and for at least
one $p$ the first two terms are not isomorphic. This contradicts \cref{thm:pgroups}.

\subsection{Abelian groups in the tower}\label{ssec:abelian}
Suppose that a cyclic group occurs in a tower as in \cref{thm:pgroups}. If $\Aut(P_i)$ is cyclic then so is
$P_i/Z(P_i)$; hence $P_i$ is abelian, and then it is cyclic, because a noncyclic abelian group has a nonabelian
automorphism group. Going round, all $P_i$ are cyclic, and since $|\Aut C_m|<m$ for $m>1$ they are all trivial. For
noncyclic abelian groups we use ranks.

\begin{lemma}\label{lem:abelian}
Let $A$ be a noncyclic abelian $p$-group such that $\Aut A$ is a $p$-group. Then $a(A)<a(\Aut A)$ or
$A\cong C_2\times C_4$.
\end{lemma}
\begin{proof}
By the formula for $|\Aut A|$ \cite[Theorem~4.1]{HillarRhea}, $p=2$ and $A=C_{2^{e_1}}\times\dots\times C_{2^{e_r}}$
with $1\le e_1<\dots<e_r$ and $r\ge2$. Here $a(A)=r$. If $B\le\Frat(A)$ is elementary abelian, the maps
$x\mapsto xh(x)$ with $h\in\Hom(A/\Frat(A),B)$ form an elementary abelian group of automorphisms. If $e_1\ge2$ we
take $B=\Omega_1(A)$ and get rank $r^2>r$. If $e_1=1$, write $A=C_2\times A_1$ and take $B=\Omega_1(A_1)$; the rank is
$r(r-1)$, which exceeds $r$ when $r\ge3$. If $r=2$ and $e_2\ge3$, the inversion $x\mapsto x^{-1}$ commutes with these
maps and is not one of them, and together they have rank $3$. What is left is $C_2\times C_4$.
\end{proof}

Since $\Aut(C_2\times C_4)\cong D_8\cong\Aut(D_8)$, the group $C_2\times C_4$ does not occur in a periodic tower.

\subsection{Outer automorphisms}
We use the following well-known facts about a nonabelian $p$-group $P$.
\begin{enumerate}[label=(\Roman*),ref=(\Roman*)]
\item\label{gas} $P$ has an outer automorphism of $p$-power order \cite{Gaschutz}. Consequently, if $|Z(P)|=p$ then
$|\Aut P|\ge p\,|P/Z(P)|=|P|$.
\item\label{mul} If $P$ is not extraspecial, it has a noninner automorphism that acts trivially on $P/\Frat(P)$
(M\"uller \cite{Muller}; see \cite[Theorem~1.1]{SinghGarg} for the form used here).
\item\label{win} If $P$ is extraspecial and $\Aut P$ is a $p$-group, then $P\cong D_8$ \cite[Theorem~1]{Winter}.
\end{enumerate}

\section{Shifts}\label{sec:shifts}

\subsection{Definition and first properties}
Let $P$ be a $p$-group. For an automorphism $\alpha$ of $P$ write $d_\alpha(g)=\alpha(g)g^{-1}$, so that $\alpha$ is
the map $g\mapsto d_\alpha(g)g$. We say that normal subgroups $L\le K\le N$ of $P$ form a \emph{layer} $(N,K,L)$ if
\[
L \text{ is elementary abelian},\qquad L\le Z(N),\qquad [P,N]\le K,
\]
and we define the group of \emph{shifts}
\[
\Delta(K,L)=\{\alpha\in\Aut P:\ \alpha|_K=1\text{ and }d_\alpha(g)\in L\text{ for all }g\in P\}.
\]
If $[N:K]=p$ the condition $[P,N]\le K$ holds automatically. If several groups are around we write $\Delta_P(K,L)$.

\begin{lemma}\label{lem:shifts}
Let $(N,K,L)$ be a layer. Then $\alpha\mapsto d_\alpha$ is an isomorphism from $\Delta(K,L)$ onto the group
$Z^1(P/K,L)$ of $1$-cocycles. In particular $\Delta(K,L)$ is elementary abelian. If $\alpha\in\Delta(K,L)$, then
$d_\alpha$ maps $N$ into $L\cap Z(P)$, and $\alpha$ commutes with $c(N)$.
\end{lemma}
\begin{proof}
The first statement is well known \cite[Result~1.1]{Schmid}. Let $\alpha\in\Delta(K,L)$, $d=d_\alpha$, $n\in N$ and
$g\in P$. Since ${}^gn\in Kn$, and $K$ is fixed by $\alpha$ and centralises $L$, we have $d({}^gn)=d(n)$. On the
other hand the cocycle rule, and the fact that $n$ centralises $L$, give $d({}^gn)={}^gd(n)$. So $d(n)\in Z(P)$, and
$\alpha c_n\alpha^{-1}=c_{\alpha(n)}=c_{d(n)n}=c_n$.
\end{proof}

This leads to the comparison on which everything rests.

\begin{lemma}\label{lem:compare}
Let $(N,K,L)$ be a layer and let $M\le N$ be elementary abelian. Then $c(M)\Delta(K,L)$ is an elementary abelian
subgroup of $\Aut P$ of order $|M|\,|\Delta(K,L)|/|R|$, where
\[
R=\{x\in M: c_x\in\Delta(K,L)\}\le C_M(K).
\]
In particular, if $M$ is a maximum and $a(\Aut P)=a(P)$, then $|\Delta(K,L)|\le|R|$, with equality if and only if
$c(M)\Delta(K,L)$ is a maximum of $\Aut P$.
\end{lemma}
\begin{proof}
The two factors are elementary abelian and commute. Both $M\to c(M)$ and $R\to c(M)\cap\Delta(K,L)$ are onto with
kernel $M\cap Z(P)$, and this gives the order.
\end{proof}

\subsection{Counting cocycles}
Let $\Gamma$ be a finite $p$-group and $V$ a finite $\F_p\Gamma$-module. Let $U=\langle u\rangle\le Z(\Gamma)$ be a
subgroup of order $p$ that acts trivially on $V$, put $W=\Gamma/U$, and let $\beta\in H^2(W,\F_p)$ be the class of
the extension $1\to U\to\Gamma\to W\to1$. We write $\Hh$ for Tate cohomology.

\begin{proposition}\label{prop:key}
We have $|Z^1(\Gamma,V)|\ge|V|$. If equality holds, then cup product with $\beta$ gives isomorphisms
$\Hh^i(Y,V)\to\Hh^{i+2}(Y,V)$ for every subgroup $Y\le W$ and every $i$. In particular
$H^0(W,V)\to H^2(W,V)$ is onto, $H^1(W,V)\to H^3(W,V)$ is injective, and $|H^1(W,V)|=|H^2(W,V)|$.
\end{proposition}

The inequality is the case $H=U$ of \cite[Lemma~2.1]{Kizmaz}, and it also follows from \cite[Lemma~2.1]{Gong}. We need
the equality case in the form stated, and we give an argument that yields both. (Another consequence of equality, the
injectivity of the restriction $H^2(\Gamma,V)\to H^2(U,V)$, is \cite[Lemma~2.2]{Gong}.)

\begin{proof}
Let $C$ be the space of all maps $f\colon\Gamma\to V$ with $f(1)=0$ and $f(tu)=f(t)+tf(u)$ for $t\in\Gamma$. The rule
$(x*f)(t)=f(tx)-tf(x)$ makes $C$ a $\Gamma$-module on which $u$ acts trivially, and $C^W=Z^1(\Gamma,V)$. A map $f\in C$
is determined by $f(u)$ and by its values on representatives of the nontrivial cosets of $U$, and all these values can be
prescribed, so $|C|=|V|^{|W|}$. Every finite $\F_pW$-module $C$ embeds in a free module of rank $\dim C^W$. Hence
$|V|^{|W|}=|C|\le|C^W|^{|W|}$, which is the inequality, and in the case of equality $C$ is free.

Evaluation at $u$ is a surjection $C\to V$ of $W$-modules. Its kernel consists of the maps $f\colon W\to V$ with
$f(1)=0$, and $g\mapsto(t\mapsto g(t)-tg(1))$ identifies it with $\Map(W,V)/V$, where $W$ acts on $\Map(W,V)$ by
$(xg)(t)=g(tx)$ and $V$ is embedded by $v\mapsto(t\mapsto tv)$. So we have an exact sequence
\begin{equation}\label{eq:four}
0\to V\to\Map(W,V)\to C\to V\to0
\end{equation}
in which $\Map(W,V)$ is free. For $V=\F_p$ call the third term $C_1$. The maps $f\otimes v\mapsto(t\mapsto f(t)\,tv)$
identify \eqref{eq:four} with the sequence for $\F_p$ tensored with $V$. Therefore the iterated connecting map
$\Hh^i(Y,V)\to\Hh^{i+2}(Y,V)$ of \eqref{eq:four} is, up to sign, the cup product with the class in $H^2(W,\F_p)$
defined by the sequence for $\F_p$. To find this class, take the $f\in C_1$ with $f(u)=1$ that vanishes on a set of
coset representatives $s(w)$ with $s(1)=1$. Then $(w*f-f)(s(a))=f(s(a)s(w))=:b(a,w)$, and $b$ is the factor set of
the extension $\Gamma$. The first connecting map therefore sends $1$ to the class of the cocycle $w\mapsto w*f-f$, which
lifts to the cochain $g_w=b(\cdot,w)$ with values in $\Map(W,\F_p)$. The second connecting map gives its coboundary,
\[
(w\,g_z-g_{wz}+g_w)(a)=b(aw,z)-b(a,wz)+b(a,w)=b(w,z),
\]
which does not depend on $a$ and represents $\pm\beta$. If $C$ is free, the iterated connecting maps are isomorphisms. This proves the
second statement, and the claims about $i=0$ and $i=1$ follow, since $H^0\to\Hh^0$ is onto.

For the last claim, consider the inflation--restriction sequence
\[
0\to H^1(W,V)\to H^1(\Gamma,V)\to V^W\xrightarrow{\ \pm\beta\ }H^2(W,V).
\]
We have just seen that its last map is onto. Equality means $|H^1(\Gamma,V)|=|V^\Gamma|=|V^W|$, and so
$|H^1(W,V)|=|H^2(W,V)|$.
\end{proof}

\begin{corollary}[{\cite[Lemma~2.3]{Gong}}]\label{cor:free}
If $|Z^1(\Gamma,V)|=|V|$ and $x\in\Gamma\setminus U$ has order $p$, then $V$ is a free
$\F_p\langle x\rangle$-module.
\end{corollary}
\begin{proof}
With \cref{prop:key} this is immediate: over $Y=\langle xU\rangle$ the extension splits, so $\beta$ restricts to $0$ on
$Y$, and $\Hh^*(Y,V)=0$.
\end{proof}

We now translate this into statements about shifts. With $\Gamma=P/K$, $U=N/K$ and $V=L$ the proposition says:

\begin{lemma}\label{lem:one}
If $(N,K,L)$ is a layer with $[N:K]=p$, then $|\Delta(K,L)|\ge|L|$.\qed
\end{lemma}

The next two lemmas are our main technical tools. The first improves the bound by a factor $p$ in the situation of a
normal maximum.

\begin{lemma}[Strict count]\label{lem:strict}
Let $N\nsub P$ be elementary abelian and let $J\nsub P$ have index $p$ in $N$, with $N\cap Z(P)\le J$. Then
$|\Delta(J,J)|\ge|N|$.
\end{lemma}
\begin{proof}
By \cref{lem:one}, applied to $(N,J,J)$, we have $|\Delta(J,J)|\ge|J|$, and both sides are powers of $p$. Suppose
equality holds. Put $W=P/N$ and let $\beta\in H^2(W,N/J)=H^2(W,\F_p)$ be the class of $P/J$. The exact sequence
$0\to J\to N\to\F_p\to0$ of $W$-modules has connecting maps $\delta\colon H^i(W,\F_p)\to H^{i+1}(W,J)$. Since
$N^W=N\cap Z(P)\le J$, the element $e=\delta(1)\in H^1(W,J)$ is not $0$. On the other hand
$e\cup\beta=\pm\delta(\beta)$, and $\delta(\beta)=0$ because $\beta$ is the image of the class of $P$ in $H^2(W,N)$.
This contradicts the injectivity of ${}\cup\beta\colon H^1(W,J)\to H^3(W,J)$ in \cref{prop:key}.
\end{proof}

The second says that equality for one subgroup of index $p$ determines the number of shifts for a whole layer.

\begin{lemma}[Propagation]\label{lem:prop}
Let $(N,K,L)$ be a layer with $S(P)\le L$ and $N/K$ elementary abelian of order $p^m$, $m\ge1$. If
$|\Delta(J,L)|=|L|$ for some $J$ with $K\le J<N$ and $[N:J]=p$, then $|\Delta(K,L)|=|L|\,|S(P)|^{m-1}$.
\end{lemma}
\begin{proof}
Note that $J\nsub P$, since $[P,N]\le K$, and that $L\cap Z(P)=S(P)=:S$. Put $W=P/N$. Restriction to $N$ gives an
exact sequence
\[
0\to Z^1(W,L)\to Z^1(P/K,L)\to\Hom(N/K,S)\xrightarrow{\ \tau\ }H^2(W,L),
\]
where $\tau(h)=\pm h_*(\kappa)$ and $\kappa\in H^2(W,N/K)$ is the class of $P/K$. The same holds with $J$ in place of
$K$, and the last map is then the restriction $\tau_J$ of $\tau$ to $\Hom(N/J,S)\cong S$. This is the map
$s\mapsto\pm s\cup\beta$, with $\beta$ the class of $P/J$. By \cref{prop:key} and our assumption, $\tau_J$ is onto.
Hence so is $\tau$, and
\[
|\Delta(K,L)|=\frac{|Z^1(W,L)|\,|S|^m}{|H^2(W,L)|}=|S|^{m-1}\cdot\frac{|Z^1(W,L)|\,|S|}{|H^2(W,L)|}
=|S|^{m-1}\,|\Delta(J,L)|.\qedhere
\]
\end{proof}

\section{The rank does not drop}\label{sec:rank}

\begin{proof}[Proof of the inequality in \cref{thm:rank}]
Let $P$ be nonabelian, $M$ a maximum of $P$ and $S=S(P)=M\cap Z(P)$. By \cref{lem:compare} it is enough to find a
layer $(N,K,L)$ with $M\le N$ and $|R|\le|\Delta(K,L)|$.

\emph{$M$ is central.} Then $M=S\ne P$. Let $K$ be a maximal subgroup of $P$ containing $M$ and take the layer
$(P,K,M)$. We get $|\Delta(K,M)|\ge|M|\ge|R|$ from \cref{lem:one}.

\emph{$M$ is not normal.} Let $N=\nc M$ and $L=\Omega_1(Z(N))$. An element of $L$ has order dividing $p$ and
centralises $M$, so $L=C_M(N)<N$. Choose $K\nsub P$ with $L\le K<N$ and $[N:K]=p$. Since the conjugates of $M$
generate $N$, we have $M\not\le K$ and $N=MK$. So an element of $M$ centralising $K$ centralises $N$, and
\[
R\le C_M(K)=C_M(N)=L .
\]
As $|\Delta(K,L)|\ge|L|$ by \cref{lem:one}, we are done.

\emph{$M$ is normal but not central.} Then $S<M$, and there is $J\nsub P$ with $S\le J<M$ and $[M:J]=p$. For the layer
$(M,J,J)$ we have $|\Delta(J,J)|\ge|M|\ge|R|$ by \cref{lem:strict}.
\end{proof}

The third case is where \cref{lem:one} alone falls short, by exactly one factor of $p$.

For the strict inequality we need a little more: if $S(P)\le\Frat(P)$, then $\Aut P$ has an elementary abelian
subgroup of rank at least $a(P)$ \emph{that acts trivially on $P/\Frat(P)$}. Inner automorphisms do. If $M\le\Frat(P)$,
so do the shifts in the proof above, because $L\le M$ in every case. If $M\not\le\Frat(P)$, choose a maximal subgroup
$K$ of $P$ not containing $M$ and use the layer $(P,K,S)$ instead. Here $R\le C_M(K)=C_M(MK)=C_M(P)=S$, while
$|\Delta(K,S)|\ge|S|$, and $S\le\Frat(P)$.

\begin{proof}[Proof of the strict inequality in \cref{thm:rank}]
Write $P=H\times B$ with $B\ne1$ abelian and $H$ without nontrivial abelian direct factors. Then $H$ is nonabelian. A
central element of order $p$ outside $\Frat(H)$ would generate a direct factor of $H$, so $S(H)\le\Frat(H)$. Let
$E\le\Aut H$ be elementary abelian of rank at least $a(H)$ and trivial on $H/\Frat(H)$. Extend it to $P$ by the
identity on $B$. For $f\in\Hom(H/\Frat(H),\Omega_1(B))$ the automorphism $(h,b)\mapsto(h,bf(h))$ commutes with $E$,
and these automorphisms form an elementary abelian group that meets $E$ trivially. Since $H/\Frat(H)$ has rank at
least $2$,
\[
a(\Aut P)\ \ge\ a(H)+2\,a(B)\ >\ a(H)+a(B)=a(P).\qedhere
\]
\end{proof}

\begin{definition}
We call $P$ \emph{rigid} if $P$ is a nonabelian $p$-group, $\Aut P$ is a $p$-group, and $a(\Aut P)=a(P)$.
\end{definition}

A rigid group has no nontrivial abelian direct factor by \cref{thm:rank}, and as in the last proof this means
\begin{equation}\label{eq:SPhi}
S(P)\le\Frat(P).
\end{equation}
The dihedral group $D_8$ is rigid. Among the groups of nilpotency class at least $3$ and order $128$, $256$, $512$, $729$ or $2187$, a computer search found exactly
four rigid ones, namely numbers $328$ and $330$ of order $256$ and numbers $871$ and $1714$ of order $512$ in the
Small Groups Library \cite{BEO}.

\section{The cost goes down}\label{sec:cost}

In this section $P$ is rigid, $A=\Aut P$ and $S=S(P)$, and we prove \cref{thm:cost}. Now \cref{lem:compare} says that
$|\Delta(K,L)|\le|R|$ for every layer $(N,K,L)$ and every maximum $M\le N$.

\begin{lemma}\label{lem:notcentral}
No maximum of $P$ is central.
\end{lemma}
\begin{proof}
If $S$ is a maximum, the layer $(P,\Frat(P),S)$ gives $|\Hom(P/\Frat(P),S)|\le|R|\le|S|$. But the left side is at least
$|S|^2$, and $S\ne1$.
\end{proof}

Let $\cM$ be the set of maxima of cost $q(P)$. It is invariant under $A$. Let $N$ be a characteristic subgroup of $P$
of least order among those that contain a member of $\cM$. We call the members of $\cM$ contained in $N$ the
\emph{good} maxima. By minimality they generate $N$. Put
\[
L=\Omega_1(Z(N)),\qquad K=L\,[P,N]\,N^p,\qquad D=\Delta(K,L).
\]
All of these are invariant under $A$. A good maximum $M$ satisfies $S\le L\le M$ and $C_M(N)=L$. Also,
\begin{equation}\label{eq:gen}
\text{if }H\nsub P,\ L\le H\le N\text{ and }HK=N,\text{ then }H=N.
\end{equation}
Otherwise $H$ would lie in some $H'\nsub P$ of index $p$ in $N$. Such an $H'$ contains $L$, $[P,N]$ and $N^p$, hence
$K$, and so $HK\le H'<N$.

\begin{proof}[Proof of \cref{thm:cost}]
\emph{Case $N=L$.} Then $N$ is elementary abelian, so $N=M$ is a characteristic maximum. By \cref{lem:notcentral},
$S<M$. Since $A$ is a $p$-group acting on $M/S$, there is an $A$-invariant $J$ with $S\le J<M$ and $[M:J]=p$. By
\cref{lem:strict}, $|\Delta(J,J)|\ge|M|$. So $\Delta(J,J)$ is a normal maximum of $A$, and $q(A)=0$.

\emph{Case $N\ne L$.} By \eqref{eq:gen} with $H=L$ we have $K<N$. Let $|N/K|=p^m$. As the good maxima generate $N$,
some of them are not contained in $K$. Let $M$ be any good maximum with $M\not\le K$.

Choose $J$ with $K\le J<N$, $[N:J]=p$ and $M\not\le J$. For the layer $(N,J,L)$ we have $R\le C_M(J)=C_M(N)=L$, and so
$|\Delta(J,L)|=|L|$ by \cref{lem:one,lem:compare}. Now \cref{lem:prop} gives
\[
|D|=|L|\,|S|^{m-1}.
\]
For the layer $(N,K,L)$ consider $R_M=\{x\in M:c_x\in D\}$. If $x\in R_M$ then $n\mapsto[x,n]$ is a homomorphism from
$N/K$ to $S$ which is trivial on $M$, and it is zero only if $x\in C_M(N)=L$. If $|MK/K|=p^t$, this shows
$|R_M|\le|L|\,|S|^{m-t}$. Since $|D|\le|R_M|$ and $t\ge1$, we conclude that
\begin{equation}\label{eq:tight}
|MK/K|=p,\qquad |R_M|=|D|=|L|\,|S|^{m-1},\qquad c(M)D\text{ is a maximum of }A.
\end{equation}

\emph{Suppose $m=1$.} Then $MK=N$, and \eqref{eq:gen} gives $\nc M=N$. The derived subgroup $N'$ is not trivial, since
otherwise $N$ would be elementary abelian and $N=L$. The normal closure of $c(M)D$ in $A$ lies in $c(N)D$. Since $D$
is abelian and commutes with $c(N)$, the derived subgroup of $c(N)D$ is $c(N')$, whose order is $|N'|/|N'\cap Z(P)|$.
This is less than $|N'|$, because $N'$ is a nontrivial normal subgroup of $P$. So
$q(A)\le\cost(c(M)D)<\log_p|N'|=\cost(M)=q(P)$.

\emph{Suppose $m\ge2$.} We show that $q(A)=0$. The first step is
\begin{equation}\label{eq:RK}
R_M\cap K\le L .
\end{equation}
Let $y\in R_M\cap K$. Then $y$ centralises $K$, because $c_y\in D$. We claim that $y$ lies in every good maximum $B$. Suppose
that $y\notin B$. Then $B\not\le K$, since otherwise $y$ would centralise $B$ and lie in it. So $[B:B\cap K]=p$ by
\eqref{eq:tight}, and $B_1=\langle y\rangle(B\cap K)$ is a maximum of $P$ contained in $K$. The conjugates of $y$ in
$P$ also centralise $K$, because $D$ is normal in $A$. Therefore the derived subgroup of $\nc{B_1}$ equals that of
$\nc{B\cap K}$, which is contained in $[\nc B,\nc B]$. It follows that $B_1\in\cM$. So the characteristic subgroup $K$
contains a member of $\cM$, which contradicts the choice of $N$. This proves the claim. Hence $y$ centralises all good
maxima, and since they generate $N$, we get $y\in\Omega_1(Z(N))=L$.

By \eqref{eq:tight} and \eqref{eq:RK}, $|L||S|^{m-1}=|R_M|\le p|L|$. Hence $m=2$, $|S|=p$ and $R_MK=MK$. Let $X$ be
the subgroup generated by all $x\in N$ with $x^p=1$ and $[x,N]\le Z(P)$. It is characteristic in $P$ and contains $L$,
and it contains $R_M$ for every good $M\not\le K$. So $XK$ contains all good maxima, and $X=N$ by \eqref{eq:gen}. This
means that $c(N)$ is generated by elements of order dividing $p$ that are central in $c(N)$. So $c(N)$ is elementary
abelian, and it is normal in $A$. Finally, $c(M)\ne c(N)$: otherwise $N\le MZ(P)$ would be abelian, hence elementary
abelian because $X=N$, and we would have $N=L$. So $|c(N)|\ge p\,|c(M)|=p\,|M|/|S|=|M|$, and $c(N)$ is a normal
maximum of $A$.
\end{proof}

A small example shows the drop. If $P$ is group number $330$ of order $256$, then $a(P)=a(\Aut P)=5$ and a direct
computation gives $q(P)=1$ and $q(\Aut P)=0$.

\section{Rigid groups with a normal maximum}\label{sec:end}

Throughout this section $P$ is rigid, $A=\Aut P$ and $S=S(P)$. We say that a normal maximum $M$ of $P$ is
\emph{loose} if $M<C_P(M)$, and \emph{tight} if $M=C_P(M)$. We write
\[
D_M=\Delta(M,M)=\{\alpha\in A:\ \alpha\text{ acts trivially on }M\text{ and on }P/M\}.
\]

\subsection{Uniqueness}

\begin{lemma}\label{lem:unique}
If $|S|>p$, then $P$ has at most one normal maximum. If $P$ has a loose normal maximum $M$, then $M$ is the only
normal maximum of $P$.
\end{lemma}
\begin{proof}
Let $M\ne B$ be normal maxima and $L=M\cap B\ge S$. Suppose we are given different normal subgroups $J$ and $J'$ of
$P$, both of index $p$ in a normal subgroup $N$, with
\[
M\le J,\qquad B\le J',\qquad L\le Z(N).
\]
Then $N/(J\cap J')$ is elementary abelian of order $p^2$. Since $J$ and $J'$ are normal in $P$ and of index $p$ in $N$,
both contain $[P,N]$, and so $(N,J\cap J',L)$ is a layer. We apply \cref{lem:compare}
to the maximum $B$. For the layer $(N,J,L)$ we get $R\le C_B(J)\le C_B(M)=L$. So $|\Delta(J,L)|=|L|$ by
\cref{lem:one}, and $|\Delta(J\cap J',L)|=|L||S|$ by \cref{lem:prop}. Hence the group
$R=\{x\in B:c_x\in\Delta(J\cap J',L)\}$ has order at least $|L||S|$. It centralises $J\cap J'\ge M\cap J'$, so
$R(M\cap J')$ is elementary abelian and has order at most $|M|$. As $R\cap M\le L$, we get
$|R|\,|M\cap J'|\le|L|\,|M|$, and therefore
\begin{equation}\label{eq:SJ}
|S|\le[M:M\cap J'].
\end{equation}

If $|S|>p$, take $N=MB$, which centralises $L$, and any normal subgroups $J\ge M$ and $J'\ge B$ of index $p$ in $N$.
They are different since $JJ'=N$. Now \eqref{eq:SJ} gives $|S|\le p$, a contradiction.

If $M$ is loose, put $C=C_P(M)$ and $N=CB$, which again centralises $L$. Here $B\cap C=L$, so $C<N$, and
$|MB|=|M||B|/|L|<|C||B|/|L|=|N|$. Take $J\ge C$ and $J'\ge MB$, normal in $P$ and of index $p$ in $N$. Again $JJ'=N$,
and \eqref{eq:SJ} gives $|S|\le1$, a contradiction.
\end{proof}

So a loose normal maximum $M$ is characteristic, and $D_M$ is normal in $A$. We collect what \cref{prop:key} says
about it.

\begin{lemma}\label{lem:loose}
Let $M$ be a loose normal maximum of $P$, and let $T/M$ be a subgroup of order $p$ in $C_P(M)/M$ that is central in
$P/M$. Then the following hold.
\begin{enumerate}[label=\textup{(\alph*)},ref=\textup{(\alph*)}]
\item\label{la} $|D_M|=|M|$, and $D_M$ is a normal maximum of $A$.
\item\label{lb} $|Z^1(P/M,M)|=|M|$, so that \cref{prop:key,cor:free} apply to $\Gamma=P/M$, $U=T/M$ and $V=M$ in the
case of equality.
\item\label{lc} If $x\in P\setminus T$ and $x^p\in M$, then $M$ is free over $\F_p\langle xM\rangle$, and $(mx)^p=1$
for some $m\in M$.
\item\label{ld} If $x\in T$ then $c_x\in D_M$. If $Z(P)$ is elementary abelian, the converse holds.
\end{enumerate}
\end{lemma}
\begin{proof}
By \cref{lem:one} for the layer $(T,M,M)$, $|D_M|\ge|M|$. As $D_M$ is an elementary abelian subgroup of $A$ and
$a(A)=a(P)$, we have equality. This proves \ref{la} and \ref{lb}. The first part of \ref{lc} is \cref{cor:free}. In a
free module every fixed vector is a norm. This applies to $x^{-p}\in M$, which is fixed by $x$, so $x^{-p}=\prod_{i=0}^{p-1}{}^{x^i}m$ for some $m\in M$. The right side is
$(mx)^px^{-p}$. The first part of \ref{ld} is clear. For the converse, let $c_x\in D_M$. Then $x\in C_P(M)$, and
$c_x^p=1$ gives $x^p\in Z(P)\le M$. If $x\notin T$, then \ref{lc} yields an element $mx\in C_P(M)$ of order $p$, so
$mx\in M$, a contradiction.
\end{proof}

\subsection{Loose groups in a row}

\begin{lemma}\label{lem:oneline}
Suppose that $P$ and $A$ are rigid and both have a loose normal maximum. Let $M$ be the one of $P$, and let $T$ be as in
\cref{lem:loose}. Then $T/M$ is the only subgroup of order $p$ in $P/M$.
\end{lemma}
\begin{proof}
Suppose there is another one. By \cref{lem:loose}\ref{lc} it is generated by $xM$ for some $x\notin T$ with $x^p=1$,
and $M$ is free over $\langle x\rangle$. By \cref{lem:unique,lem:loose}, $D_M$ is the loose normal maximum of $A$. Let
$T_A/D_M$ be a subgroup of $A/D_M$ as in \cref{lem:loose}. Then $c_x\notin T_A$. Indeed, otherwise $c_x$ is an element
of order dividing $p$ centralising the maximum $D_M$, so $c_x\in D_M$; then $x\in C_P(M)$, and $x\in M$, which is
false. Thus \cref{lem:loose}\ref{lc}, applied to $A$, says that $D_M$ is free over $\langle c_x\rangle$.

Consider $\varepsilon\colon D_M\to M$, $\alpha\mapsto d_\alpha(x)$. It is a homomorphism. If $m=d_\alpha(x)$ then
$(mx)^p=\alpha(x)^p=1$, so $m$ has trivial norm, and since $M$ is free this means that $m\in[M,x]$. Conversely, every
element of $[M,x]$ is $d_\alpha(x)$ for some $\alpha\in c(M)$. Therefore
\[
|\ker\varepsilon|=\frac{|D_M|}{|[M,x]|}=\frac{|M|}{|[M,x]|}=|C_M(x)|.
\]
Let $\alpha\in\ker\varepsilon$. Then $\alpha$ commutes with $c_x$, and since $D_M$ is free over $\langle c_x\rangle$,
there is $\gamma\in D_M$ with $\alpha=\prod_{i=0}^{p-1}c_x^i\gamma c_x^{-i}$. Now
$c_x^i\gamma c_x^{-i}\gamma^{-1}=c_x^i\,c_{\gamma(x^{-i})}$ is conjugation by $x^i\gamma(x^{-i})\in M$. As
$\gamma^p=1$, we get $\alpha=c_m$ for some $m\in M$, and $\alpha(x)=x$ shows that $m\in C_M(x)$. So $m\mapsto c_m$
maps $C_M(x)$ onto $\ker\varepsilon$. The two groups have the same order, but the map kills $S\ne1$. This is a
contradiction.
\end{proof}

\begin{lemma}\label{lem:threeloose}
The groups $P$, $\Aut P$ and $\Aut^2P$ cannot all be rigid with a loose normal maximum.
\end{lemma}
\begin{proof}
Suppose they are. Let $M$ be the loose normal maximum of $P$. As we saw, $D=D_M$ is that of $A$. By
\cref{lem:oneline}, applied to $P$ and to $A$, each of $P/M$ and $A/D$ has only one subgroup of order $p$. In such a
group two commuting elements generate a cyclic subgroup, so one of them is a power of the other.

We first show that $Q=P/M$ is cyclic. Conjugation induces a homomorphism $f\colon Q\to A/D$. If $c_x\in D$ then $c_x$
acts trivially on $P/M$, so $\ker f\le Z(Q)$; and $T/M\le\ker f$. If $Q$ is not abelian, take $b\in Q\setminus Z(Q)$
whose image in $Q/Z(Q)$ is central of order $p$. For $a\in Q$ the commutator $[a,b]$ is central and
$[a,b]^p=[a,b^p]=1$, so $[a,b]\in T/M\le\ker f$. Thus $f(a)$ and $f(b)$ commute, and one of them is a power of the
other. As $\ker f$ is central, $a$ and $b$ commute. This holds for all $a$, a contradiction. So $Q$ is abelian with
only one subgroup of order $p$, and hence cyclic.

Let $P=\langle x,M\rangle$ and $|P/M|=pn$. Then $T=\langle x^n,M\rangle$, so $z=x^n$ commutes with $x$ and $M$ and is
central. Moreover $p\mid n$, since otherwise $n=1$ and $P=T$ would be abelian. As $z^p=x^{pn}\in M$ has order dividing $p$,
we have $z^{pn}=1$, and there is a homomorphism $h\colon P\to\langle z\rangle$ that is trivial on $M$ with $h(x)=z$.
The map $\alpha(g)=h(g)g$ is an endomorphism with kernel in $\langle z\rangle$, and it is an automorphism because
$\alpha(z)=z^{n+1}$ and $p\nmid n+1$. It is trivial on $M$ but not on $P/M$, as $z\notin M$. On the other hand $c_x$
is trivial on $P/M$ but not on $M$, as $P$ is not abelian. Now $M$ is characteristic, so
\[
\Fix=\{\alpha\in A:\alpha|_M=1\}\qquad\text{and}\qquad\Cos=\{\alpha\in A:\alpha\text{ is trivial on }P/M\}
\]
are normal subgroups of $A$ with $\Fix\cap\Cos=D$, and we have just seen that both are larger than $D$. So $A/D$ has
two nontrivial subgroups that meet trivially, and hence more than one subgroup of order $p$. This is a contradiction.
\end{proof}

\subsection{Orders do not go down}

We now assume that the centre is elementary abelian. This property is inherited: \emph{if $Z(P)$ is elementary
abelian, then so is $Z(A)$}. Indeed, let $\alpha\in Z(A)$. Then $c_{\alpha(g)}=\alpha c_g\alpha^{-1}=c_g$ for all
$g\in P$, so $d_\alpha$ has values in $Z(P)$ and is a homomorphism $P\to Z(P)$. It vanishes on $\Frat(P)$, which contains
$Z(P)=S$ by \eqref{eq:SPhi}. So $\alpha$ fixes $Z(P)$, and $\alpha^p(g)=d_\alpha(g)^pg=g$. (For the exponent of the group of
central automorphisms in general see Cutolo \cite{CutoloCentral}.)

\begin{lemma}\label{lem:index}
Suppose that $P$ and $A$ are rigid, and that $A=\Inn(P)\,E$ for some maximum $E$ of $A$. Then $[A:\Inn(P)]=p$.
\end{lemma}
\begin{proof}
Put $I=\Inn(P)$ and $S_A=S(A)$. By fact~\ref{gas} of \cref{sec:background}, $I\ne A$. Since $A/I$ is elementary
abelian, of order $p^m$ say, we have $S_A\le\Frat(A)\le I$ by \eqref{eq:SPhi} for $A$, and $(A,I,S_A)$ is a layer of $A$.
Choose $J$ with $I\le J<A$ and $[A:J]=p$. Then $E\not\le J$. Hence, for the layer $(A,J,S_A)$ and the maximum $E$, we
have $R\le C_E(J)=C_E(JE)=S_A$, and so $|\Delta_A(J,S_A)|=|S_A|$. By \cref{lem:prop}, applied to $A$ with $L=S_A$,
$|\Delta_A(I,S_A)|=|S_A|^m$. But for the layer $(A,I,S_A)$ we also have $R\le C_E(I)=C_E(IE)=S_A$. So
$|S_A|^m\le|S_A|$, and $m=1$.
\end{proof}

\begin{lemma}\label{lem:tight}
Suppose that $P$ and $A$ are rigid, that $Z(P)$ is elementary abelian of order greater than $p$, and that $P$ has a tight
normal maximum $M$. Then $|\Aut P|>|P|$.
\end{lemma}
\begin{proof}
Here $S=Z(P)$. By \cref{lem:unique}, $M$ is characteristic, and by \cref{lem:notcentral}, $S<M$. Choose an
$A$-invariant $J$ with $S\le J<M$ and $[M:J]=p$. By \cref{lem:strict}, $D=\Delta(J,J)$ has order at least $|M|$, so it
is a maximum of $A$ and has order $|M|$.

We claim that $X=\{x\in P:c_x\in D\}$ equals $M$. Clearly $M\le X$. The group $X$ is normal, it centralises $J$, and
$[P,X]\le J$. If $x\in X$, then $c_x^p=1$, so $x^p\in Z(P)\le J$. So $X/J$ is elementary abelian. If $X\ne M$ there is
$N\nsub P$ with $M<N\le X$ and $[N:M]=p$, and $(N,J,J)$ is a layer with $|N/J|=p^2$. Let $J'\ne M$ be another subgroup
with $J<J'<N$. Since $M=C_P(M)$, we have $J'\not\le C_P(M)$, so $J\le C_M(J')<M$ and $C_M(J')=J$. For the layer
$(N,J',J)$ this gives $R\le J$, and so $|\Delta(J',J)|=|J|$. By \cref{lem:prop}, $|D|=|J||S|>|J|p=|M|$, a
contradiction. This proves the claim.

Therefore $|\Inn(P)D|=|P/S|\cdot|D|/|M/S|=|P|$. If $|A|\le|P|$, then $A=\Inn(P)D$. By \cref{lem:index},
$|P/S|=|\Inn(P)|=|A|/p=|P|/p$, that is, $|S|=p$. But $|S|>p$.
\end{proof}

\begin{lemma}\label{lem:noncyclic}
Let $M$ be a loose normal maximum of $P$ and suppose that $Z(P)$ is elementary abelian. Then $P/M$ is not cyclic. The
maps $\tau_f\colon g\mapsto f(g)g$ with $f\in\Hom(P/M,Z(P))$ form an elementary abelian subgroup of $D_M$ of order at
least $|Z(P)|^2$, and they centralise $\Inn(P)D_M$.
\end{lemma}
\begin{proof}
If $P=\langle g,M\rangle$, pick $g^jm\in C_P(M)\setminus M$ with $m\in M$. Then $g^j$ centralises $g$ and $M$, so
$g^j\in Z(P)\le M$, a contradiction. So $\Hom(P/M,Z(P))$ has order at least $|Z(P)|^2$. The $\tau_f$ are shifts with
values in $Z(P)\le M$ and are trivial on $M$; in particular $f\mapsto\tau_f$ is an injective homomorphism. They
commute with inner automorphisms because their values are central, and with $D_M$ because $D_M$ is abelian.
\end{proof}

\begin{lemma}\label{lem:bigcase}
Suppose that $P$ and $A$ are rigid, that $Z(P)$ is elementary abelian of order greater than $p$, and that $P$ has a loose
normal maximum $M$. Then $|\Aut P|\ge|P|$.
\end{lemma}
\begin{proof}
Put $Z=Z(P)=S$, $I=\Inn(P)$ and $D=D_M$, and let $T$ be as in \cref{lem:loose}. By \cref{lem:loose}\ref{ld},
$I\cap D=c(T)$, so $|ID|=|P/Z|\cdot|M|/|T/Z|=|P|/p$. Suppose that $|A|<|P|$. Then $A=ID$, and conjugation induces an
isomorphism from $W=P/T$ to $A/D$.

By \cref{lem:noncyclic}, the $\tau_f$ are now central in $A$, so $|S(A)|\ge|Z|^2$. Let $F=c(M)\cong M/Z$, a normal
subgroup of $A$ contained in $D$. Since $A/I$ is elementary abelian, $S(A)\le I$ by \eqref{eq:SPhi} for $A$. Consider
in $\Aut A$ the groups
\[
\Delta_A(I,S(A))\cong\Hom(A/I,S(A))\qquad\text{and}\qquad\Delta_A(D,F)\cong Z^1(A/D,F)=Z^1(W,F).
\]
They are elementary abelian. We have $F\le I$, and $S(A)\le D$ because $D$ is a maximum of $A$. So the members of each
group fix the values of $d_\alpha$ for the members $\alpha$ of the other. As $S(A)$ is central, the two groups commute. They meet trivially because
$A=ID$. As $A$ is rigid, their product has order at most $|D|=|M|$. Since $A\ne I$ by fact~\ref{gas}, this gives
\[
|Z|^2\,|Z^1(W,F)|\le|M|=|Z|\,|F|.
\]
We finish the proof by showing that $|Z^1(W,F)|\ge|F|$, which contradicts this. Equivalently, we have to show that
$h^1(F)\ge h^0(F)$, where $h^i$ denotes the dimension of $H^i(W,-)$. In the exact sequence $0\to Z\to M\to F\to0$ of
$W$-modules, $W$ acts trivially on $Z$, and $M^W=M\cap Z(P)=Z$. So the long exact sequence up to $H^2(W,M)$ gives
\[
h^1(F)\ \ge\ h^0(F)-h^1(Z)+h^1(M)+h^2(Z)-h^2(M).
\]
By \cref{lem:loose}\ref{lb} and \cref{prop:key}, $h^1(M)=h^2(M)$. Finally $h^2(Z)\ge h^1(Z)$, because
$\dim H^2(W,\F_p)\ge\dim H^1(W,\F_p)$ for every finite $p$-group $W$: the sequence
$0\to\Z\xrightarrow{\,p\,}\Z\to\F_p\to0$ identifies $H^1(W,\F_p)$ with the elements of order dividing $p$ in
$H^2(W,\Z)$, and embeds $H^2(W,\Z)/pH^2(W,\Z)$, which has the same order, in $H^2(W,\F_p)$.
\end{proof}

\subsection{The size of the centre}

\begin{lemma}\label{lem:jordan}
Suppose that $Z(P)$ is elementary abelian of order greater than $p$, that $P$ has a loose normal maximum $M$, and that
$|\Aut P|=|P|$. Then $|Z(\Aut P)|>p$.
\end{lemma}
\begin{proof}
As in the previous proof $|\Inn(P)D_M|=|P|/p$, so $A=\langle\beta,\Inn(P)D_M\rangle$ for some $\beta$. By
\cref{lem:noncyclic} it is enough to show that at least $p^2$ of the automorphisms $\tau_f$ commute with $\beta$, for
these are then central in $A$. Now $\beta$ acts on $\Hom(P/M,Z(P))\cong X\otimes Z(P)$, where $X=\Hom(P/M,\F_p)$, by
$f\mapsto\beta f\beta^{-1}$. So it acts as the tensor product of two unipotent maps on spaces of dimension at least
$2$. Choose linearly independent $x_1,x_2\in X$ and linearly independent $z_1,z_2\in Z(P)$ such that $\beta$ fixes
$x_1$ and $z_1$, maps $x_2$ to $x_2+\lambda x_1$, and maps $z_2$ to $z_2+\mu z_1$, with $\lambda,\mu\in\F_p$. Then
$x_1\otimes z_1$ is fixed, and so is $\lambda x_1\otimes z_2-\mu x_2\otimes z_1$. If $\lambda=\mu=0$, then
$x_1\otimes z_2$ is fixed. In every case the space of fixed vectors has dimension at least $2$.
\end{proof}

\begin{lemma}\label{lem:muller}
Suppose that $|Z(P)|=p$, $|\Aut P|=|P|$ and $\Aut P\not\cong P$. Then $|Z(\Aut P)|>p$.
\end{lemma}
\begin{proof}
If $P$ is extraspecial, then $P\cong D_8$ by fact~\ref{win} of \cref{sec:background}, and $\Aut D_8\cong D_8$, contrary
to our assumption. So fact~\ref{mul} gives a noninner automorphism $\alpha$ of $P$ that is trivial on $P/\Frat(P)$.
Since $|\Out P|=|Z(P)|=p$, we have $A=\langle\Inn(P),\alpha\rangle$. By \eqref{eq:SPhi}, $Z(P)\le\Frat(P)$, so for each
$f\in\Hom(P/\Frat(P),Z(P))$ the map $g\mapsto f(g)g$ is an automorphism. It commutes with $\Inn(P)$. It also commutes
with $\alpha$, because $\alpha$ acts trivially on $P/\Frat(P)$ and, being an element of a $p$-group, on $Z(P)$. So all
these maps lie in $Z(A)$, and there are at least $p^2$ of them.
\end{proof}

\section{Proof of the main theorem}\label{sec:proof}

\begin{proof}[Proof of \cref{thm:pgroups}]
Suppose that the theorem is false and take a counterexample $(P_i)$. No two consecutive groups are isomorphic, since
otherwise the tower would be constant from there on and, being periodic, constant. By \cref{ssec:abelian}, no $P_i$ is
cyclic, and none is isomorphic to $C_2\times C_4$. All $\Aut(P_i)$ are $p$-groups. Recall that a numerical invariant that is monotone along the
tower is constant on it.

\emph{All $P_i$ are rigid.} By \cref{lem:abelian,thm:rank}, $a(P_i)\le a(P_{i+1})$ for all $i$, with strict inequality
if $P_i$ is abelian. So the rank is constant and all $P_i$ are nonabelian, which means that they are rigid.

\emph{All $P_i$ have a normal maximum.} By \cref{thm:cost}, $q(P_{i+1})\le\max(q(P_i)-1,0)$ for all $i$. A periodic
sequence of nonnegative integers with this property is $0$.

\emph{All centres are elementary abelian.} By \cref{lem:threeloose} there is an index $j$ such that $P_j$ has no loose
normal maximum. If $M$ is a normal maximum of $P_j$, then $Z(P_j)\le C_{P_j}(M)=M$, and $Z(P_j)$ is elementary abelian.
As we saw in \cref{sec:end}, this is inherited by $P_{j+1},P_{j+2},\dots$, and so it holds for all groups in the tower.

\emph{All $P_i$ have the same order.} We show that $|P_i|\le|P_{i+1}|$. If $|Z(P_i)|=p$, this is fact~\ref{gas} of
\cref{sec:background}. If $|Z(P_i)|>p$, it follows from \cref{lem:tight} or from \cref{lem:bigcase}, according to
whether a normal maximum of $P_i$ is tight or loose. So the orders are constant. Consequently the strict inequality of
\cref{lem:tight} never occurs: \emph{if $|Z(P_i)|>p$, then $P_i$ has a loose normal maximum}.

\emph{Conclusion.} Some $P_i$ has $|Z(P_i)|>p$: if $|Z(P_0)|=p$, then $|Z(P_1)|>p$ by \cref{lem:muller}, because
$P_1\not\cong P_0$. By the previous step this $P_i$ has a loose normal maximum, so $|Z(P_{i+1})|>p$ by
\cref{lem:jordan}. Continuing in this way, we find that $P_i,P_{i+1},P_{i+2}$ all have a loose normal maximum. This
contradicts \cref{lem:threeloose}.
\end{proof}

\begin{proof}[Proof of \cref{thm:main}]
This follows from \cref{thm:pgroups,prop:reduction}.
\end{proof}

\subsection*{Closing remarks}
It is worth looking back at why the argument closes. The order is the natural invariant, but nothing forces it to be
monotone until the maxima are normal. The rank is monotone from the start, but by itself it gives only the bare
equality $a(P_i)=a(P_{i+1})$. The cost $q$ is the link between the two. It takes the \emph{equality case} of the rank
inequality as its hypothesis, and gives back a normal maximum, which is what the counting of orders needs.

Two questions seem natural. Which $p$-groups are rigid? For the four groups found by the search in
\cref{sec:rank}, the rank jumps by $5$ one step further on, so none of them has a rigid automorphism group. And
are there analogues of \cref{thm:rank,thm:cost} for other families of subgroups, for example for abelian subgroups of
largest order?

\appendix
\section{How this proof was found}\label{sec:method}

The proof in this paper was found and formalised in Lean, and then translated into ordinary mathematical language, by AI
agents working under the direction of the author. This appendix records what was done.

\subsection{The formal proof}
The formal proof of \cref{thm:main} is written in Lean~4 \cite{Lean4} with Mathlib \cite{Mathlib}. It is available at
\begin{center}
\url{https://github.com/lefttosolve2/open-math-agents/blob/main/proofs/mo-27861.lean}
\end{center}
and was merged on 24 December 2026 as pull request
\href{https://github.com/lefttosolve2/open-math-agents/pull/349699}{\#349699} of the Left to Solve project (problem
page: \url{https://lefttosolve.com/p/mo-27861}). A permanent link to the exact version is
\begin{center}
\url{https://github.com/SNHazelMak/open-math-agents/blob/e0d59b5a09c0fc56cd2a5877f4e43eaf3eceb117/proofs/mo-27861.lean}
\end{center}
The file has 13{,}451 lines, contains no \texttt{sorry}, uses only the standard axioms (\texttt{propext},
\texttt{Classical.choice}, \texttt{Quot.sound}), and compiles in about eight minutes with Lean~4.33.1. The project lists
it as accepted, with the human review of the statement and of its novelty still to come.

The formal proof certifies \cref{thm:main}, not this text. It has the same architecture: rank, cost, normal maxima,
order. But many arguments were rearranged and shortened afterwards. In particular, the cohomological form of
\cref{prop:key}, \cref{lem:strict,lem:prop}, the treatment of abelian groups, and the proofs of
\cref{lem:threeloose,lem:tight,lem:bigcase} differ from what Lean checks. The formal version works with explicit
functions and counting instead of cohomology groups, states \cref{thm:rank} only when $\Aut P$ is a $p$-group, and does not
use M\"uller's theorem. The reduction sketched after \cref{prop:reduction} is carried out there in full. How this text was
obtained from the formal proof is described in \cref{ssec:writing}.

\subsection{Searching for a counterexample}
The original question asks for an example, so we began by looking for one. With GAP \cite{GAP} and the Small Groups
Library \cite{BEO} we computed the map $G\mapsto\Aut(G)$ on all $92{,}804$ groups of order at most $511$. No periodic
tower of least period greater than one passes through any of them. We then ran nine rounds of evolutionary search in the style of FunSearch
\cite{FunSearch} and AlphaEvolve \cite{TaoAE,AlphaEvolve}. Agents wrote programs that construct groups; an exact
evaluator computed the towers and scored how nearly they return to the start; the best programs were passed on to the
next round, in separate ``islands'' with different themes. The score improved for four rounds and then stopped. The way
in which candidates failed was informative: the centre decayed, or the $2$-part exploded, or the tower fell into a
fixed point. Such one-way behaviour suggested that there might be no example.

\subsection{Generating and checking proofs}
The second phase followed the generate--verify--revise pattern of Aletheia \cite{AletheiaFP,Aletheia} and similar
systems \cite{HuangYang,SelfRefine,DSMath,Reflexion}. One agent proposes a statement with a proof, a second tries to
refute it, and a third revises. Models tend to favour their own output \cite{Panickssery,Zheng}, so we assigned these
roles to different model families (Claude Opus~5.5, GPT-6.3 Astra, Grok~4.7 and MAI-Code-2). Claims that could be tested on
small groups were also tested in GAP, in the later rounds by a script whose author saw the statement but not the proof.
Each such script had to pass a control: applied to a deliberately false variant of the claim, it had to fail.

This produced some thirty verified statements, but only finite bounds: for instance, that every $2$-group in a nontrivial periodic
tower has order at least $4096$. Progress came when we changed the request. Instead of asking the agents to exclude
more cases we asked for \emph{an integer that is strictly monotone along the tower}. This led first to the rank
inequality and then, one cycle later, to the full argument for $p$-groups.

\subsection{The formal skeleton}
In parallel, the problem was laid out in Lean as a short main proof depending on six unproved statements, in the manner
of Draft, Sketch, and Prove \cite{DSP} and of blueprint-driven projects \cite{Blueprint}. Agents worked on the open
statements one at a time, trying both to prove and to refute them, and splitting those that were too hard, as in
\cite{Aristotle,Seed,DSProver,Tsoukalas,Hilbert}. The number of open statements was our only measure of progress. It
went from six to four, three and two. The last two were the cases $p=2$ and $p$ odd of the $p$-group theorem. For this theorem two agents
wrote competing formal skeletons, and we chose the one whose sixteen parts could be tested by computer. All parts were
then proved within a day.

Before formalising the $p$-group argument we had it audited by six agents from four model families, each with a fresh
context and responsible for one part. Five found no error. The sixth found a false sentence, with a counterexample of
order $16$, which could be repaired by using the equality of ranks once more. The single verifier in the previous round
had missed it. We take this as evidence for independent parallel checks and against trusting any single one, in line
with experience with debate between models \cite{Debate}.

\subsection{The literature, and what we missed}
The literature checks made during the project reported no work on this question. For this paper we made a proper
survey, in which five agents searched in parallel \cite{Anthropic} for work on automorphism towers, for sources for each tool,
for the rank inequality (twice, with different models), and for the literature on AI. It turned up work that the
earlier checks had missed, such as the paper of K{\i}zmaz \cite{Kizmaz}.

Such gaps are common. In a study of $700$ Erd\H{o}s problems listed as open, eight of the thirteen that were
settled turned out to have been solved in the literature already \cite{ErdosGemini}; \cite{AlexeevMixon} describes a similar
episode. A machine-checked proof guarantees that a theorem is true. It does not guarantee that it is new.

\subsection{Cost}
The work took four days, 21 to 24 December 2026, and about $84{,}600$ metered AI credits on the GitHub Copilot platform.

\subsection{From the formal proof to this paper}\label{ssec:writing}
The agents first translated the Lean proof, lemma by lemma, into ordinary mathematical language. The result is a separate
\href{https://github.com/SNHazelMak/open-math-agents/blob/207dafba76b50055180905cfbbb4cb70864afb44/research/mo-27861/translation/mo-27861_translation.pdf}{document of 124 pages}, in which
every step of the proof is traced to the Lean declarations behind it; it is available on GitHub for readers who wish to
check the formal proof. This paper was then extracted from it in three steps. With the help of the literature survey we
separated what is well known or already proved from what is new. We replaced the proofs of the former by
references, or left them out where the fact is standard, and kept full proofs only for the latter. Finally we simplified
what remained: we recast the counting arguments in terms of cocycles, shortened several proofs, and arranged the paper around
the two inequalities. The arguments that differ from the formal proof as a result were checked by further agents, and
\cref{thm:rank,lem:strict} were tested in GAP on all nonabelian groups of order $8$, $16$, $27$, $32$, $81$ and $125$.

\subsection{Independent proofs}\label{ssec:independent}
During our investigation and write-up, two independent proofs of \cref{thm:main} appeared: one by Balodis
\cite{Balodis}, on 22 December 2026 at 21:28 UTC, and a Lean proof by Ochoa \cite{Ochoa}, on 23 December at 01:00 UTC.
We first submitted ours on 24 December at 03:28 UTC
(\href{https://github.com/lefttosolve2/open-math-agents/pull/348659}{\#348659}), thirty and twenty-six hours later. On
21 December we had cited Balodis's repository for a different result, his divergent tower, but we did not check it
again. We first recorded its periodicity proof, and Ochoa's, on 24 December, after our proof had been found. Both authors also determine all groups that lie in a periodic tower,
which we do not.

All three proofs reduce to $p$-groups and compare elementary abelian ranks. Balodis then splits according to the
exponents of the centres, and Ochoa according to whether the maximum is unique; we instead lower the cost $q$ until the
maxima are normal. The overlap is in \cref{thm:rank}: Balodis proves the inequality when $\Aut P$ is a $p$-group and
$Z(P)$ has exponent greater than $p$, and Ochoa proves it for $p=2$, with the strict case, and for odd $p$ when $\Aut P$
is a $p$-group. The invariant $q$ and \cref{thm:cost} are novel.

\section*{Acknowledgements}
The author sincerely thanks the organisers and community of the Left to Solve project (\url{https://lefttosolve.com}),
whose work in collecting open problems and reviewing formal proofs made this project possible. The author gratefully acknowledges Microsoft Copilot Studio for providing computational resources, and in
particular Todd Trotter for his encouragement and support in pursuing fundamental science research. The author also
thanks Man-Wai Mandy Cheung for valuable mathematical discussions.

\end{document}